\documentclass[12pt,a4paper]{article}
\usepackage[T1]{fontenc}
\usepackage[utf8]{inputenc}
\usepackage{amsmath,amssymb,amsthm}
\usepackage{booktabs,tabularx}
\usepackage{xcolor}

\usepackage[left=22.5mm,right=22.5mm,top=30mm,bottom=30mm]{geometry}
\usepackage{microtype}

\usepackage[colorlinks=true,
            linkcolor=primary, 
            citecolor=accent,  
            urlcolor=primary   
           ]{hyperref}

\definecolor{primary}{RGB}{18,62,122}
\definecolor{accent}{RGB}{188,36,44}
\definecolor{softfill}{RGB}{242,246,252}
\definecolor{cutfill}{RGB}{253,234,235}

\newtheorem{theorem}{Theorem}[section]
\newtheorem{lemma}[theorem]{Lemma}

\newtheorem{observation}[theorem]{Observation}
\newtheorem{question}[theorem]{Question}
\newtheorem{claim}{Claim}
\makeatletter
\@addtoreset{claim}{theorem}
\makeatother
\newenvironment{claimproof}[1][Proof]%
  {\begin{proof}[#1]}%
  {\end{proof}}

\DeclareMathOperator{\tw}{tw}
\newcommand{\BC}{\mathcal{BC}}

\title{Product structure of $K_5$-minor-free graphs}
\author{
Kaiyang Lan\thanks{School of Mathematics and Statistics, Minnan Normal University, Zhangzhou, Fujian 363000, China. Email: kylan95@126.com}
~~~
Zhen Liu\thanks{Center for Discrete Mathematics, Fuzhou University, Fuzhou, Fujian 350108, China. Email: 1552580575@qq.com}
~~~
Chuanshu Wu\thanks{Center for Discrete Mathematics, Fuzhou University, Fuzhou, Fujian 350108, China. Email: cswu97@126.com}
}
\date{}

\begin{document}
\maketitle

\begin{abstract}
We prove that for every integer $n\ge 1$, every $n$-vertex
$K_5$-minor-free graph is isomorphic to a subgraph of
$H\boxtimes K_{8\lceil\sqrt{n}\rceil}$ for some graph $H$ of treewidth
at most $2$ (equivalently, $K_4$-minor-free). This resolves a question
of Illingworth, Scott and Wood [\emph{Trans. Amer. Math. Soc. Ser. B} \textbf{11} (2024), 1233--1248].
\end{abstract}

\begingroup\small

\par
\par\endgroup

\section{Introduction}\label{sec:intro}

All graphs considered in this paper are finite, undirected and simple;
terminology and notation not defined in this section are reviewed in
Section~\ref{sec:prelim}. Graph product structure theory describes
sparse graph classes as subgraphs of strong products $\boxtimes$ of
graphs of bounded treewidth with paths or complete graphs. A landmark
result in this area is the planar graph product structure theorem of
Dujmovi\'c, Joret, Micek, Morin, Ueckerdt and Wood~\cite{DJMMUW20},
which states that every planar graph is isomorphic to a subgraph of
$H\boxtimes P\boxtimes K_3$ for some graph $H$ of treewidth
$\tw(H)\le 3$ and some path $P$.

In a complementary direction motivated by the separator theorems of
Lipton and Tarjan~\cite{LT79} and Alon, Seymour and Thomas~\cite{AST90},
Illingworth, Scott and Wood~\cite{ISW24} studied embeddings of
$n$-vertex $K_t$-minor-free graphs into strong products $H\boxtimes K_m$
with $m=O_t(\sqrt{n})$ (where the implicit constant may depend on $t$).
Because an $n$-vertex planar grid is $K_5$-minor-free of treewidth
$\Theta(\sqrt{n})$ and $\tw(H\boxtimes K_m)\le(\tw(H)+1)m-1$, the
blow-up order $\Theta(\sqrt{n})$ is optimal whenever $\tw(H)$ is bounded
by an absolute constant. Illingworth, Scott and
Wood~\cite[Theorem~2(b)]{ISW24} proved that for every integer $t\ge 4$
and every $n\ge 1$, every $n$-vertex $K_t$-minor-free graph is
isomorphic to a subgraph of
$H\boxtimes K_{\lfloor 2\sqrt{(t-3)n}\rfloor}$ for some graph $H$ with
$\tw(H)\le t-2$ (see also~\cite{CCDFGHHIJTW24,DW22} for related
results). Conversely, a theorem of Linial, Matou\v{s}ek, Sheffet and
Tardos~\cite{LMST08} implies that even for planar graphs one cannot
require $\tw(H)\le 1$ with $m=O(\sqrt{n})$ (though $m=O_t(n^{2/3})$ is
achievable when $H$ is a star~\cite{ISW24}). For $t=5$, the
upper bound gives $\tw(H)\le 3$ whereas the lower bound rules out only
$\tw(H)\le 1$. Highlighting this gap, Illingworth, Scott and Wood posed
the following question.

\begin{question}[Illingworth, Scott and Wood~{\cite[Question~2]{ISW24}}]
\label{ques:ISW}
Is every $n$-vertex $K_5$-minor-free graph \textup{(}$n\ge 1$\textup{)}
isomorphic to a subgraph of $H\boxtimes K_{O(\sqrt{n})}$ for some graph
$H$ of treewidth at most $2$?
\end{question}

A graph has treewidth at most $2$ if and only if it is $K_4$-minor-free,
making Question~\ref{ques:ISW} particularly natural within graph minor
theory.
This problem and its generalization to $K_t$-minor-free graphs~\cite{ISW24} stimulated substantial recent activity, summarized in Table~\ref{tab:comparison}.
Distel, Dujmovi\'c, Eppstein, Hickingbotham, Joret, Micek,
Morin, Seweryn and Wood~\cite{DDEHJMMW24} proved that every $n$-vertex
$K_t$-minor-free graph embeds in $H\boxtimes K_{O_t(\sqrt{n})}$ with
$\tw(H)\le 4$, and settled the planar case of Question~\ref{ques:ISW} by
showing that every $n$-vertex $K_{3,t}$-minor-free graph embeds in
$H\boxtimes K_{O(t\sqrt{n})}$ with $\tw(H)\le 2$. However,
$K_5$-minor-free graphs are not $K_{3,t}$-minor-free for any fixed $t$:
gluing $t$ copies of $K_4$ along a common triangle yields a graph of
treewidth $3$---hence $K_5$-minor-free---containing $K_{3,t}$ as a
subgraph. 
Most recently, Distel~\cite{Dis25} lowered the host treewidth for
$K_t$-minor-free graphs under $O_t(\sqrt{n})$-blow-ups to $\tw(H)\le 3$.
In another direction, Distel, Dujmovi\'c, Joret, Micek, Morin
and Wood~\cite{DDJMMW26} embedded planar graphs
and arbitrary proper minor-closed classes into
$O_t(\sqrt{n}\log^2 n)$-blow-ups of fans (obtained from a path by adding
one vertex adjacent to every vertex of the path, which have pathwidth
$2$). 

\begin{table}[!htbp]
\centering
\caption{Known bounds on \(\tw(H)\) and \(\mathcal{O}(\sqrt{n})\)-scale \(G \subseteq H \boxtimes K_m\) for minor-closed classes.}
\label{tab:comparison}
\small
\renewcommand{\arraystretch}{1.2}
\begin{tabular}{@{}llcc@{}}
\toprule
\textbf{Reference} & \textbf{Graph class} & \(\mathbf{\tw\boldsymbol{(H)}}\) & \textbf{Blow-up order \(\boldsymbol{m}\)} \\
\midrule
Illingworth et al.~\cite{ISW24}      & \(K_t\)-minor-free (\(t \geqslant 4\))      & \(\tw(H) \leqslant t - 2\) & \(\bigl\lfloor 2\sqrt{(t-3)n} \bigr\rfloor\) \\

Distel et al.~\cite{DDEHJMMW24}      & Planar / \(K_{3,t}\)-minor-free             & \(\tw(H) \leqslant 2\)     & \(\mathcal{O}(t\sqrt{n})\) \\

Distel et al.~\cite{DDEHJMMW24}      & \(K_t\)-minor-free                          & \(\tw(H) \leqslant 4\)     & \(\mathcal{O}_t(\sqrt{n})\) \\

Distel~\cite{Dis25}                  & \(K_t\)-minor-free                          & \(\tw(H) \leqslant 3\)     & \(\mathcal{O}_t(\sqrt{n})\) \\

Distel et al.~\cite{DDJMMW26}  & Planar / \(K_t\)-minor-free           
& \(\tw(H) = 2\)             & \(\mathcal{O}_t(\sqrt{n}\log^2 n)\) \\

this paper                  & \(K_5\)-minor-free
& \(\tw(H) \leqslant 2\) & \(8\lceil\sqrt{n}\rceil \) \\
\bottomrule
\end{tabular}
\end{table}

In this paper, we answer Question~\ref{ques:ISW} in the affirmative.

\begin{theorem}\label{thm:main}
For every integer $n\ge 1$, every $n$-vertex $K_5$-minor-free graph is
isomorphic to a subgraph of $H\boxtimes K_{8\lceil\sqrt{n}\rceil}$ for
some graph $H$ of treewidth at most $2$.
\end{theorem}

Although $K_5$-minor-free graphs admit a classical decomposition into
planar graphs and the eight-vertex Wagner graph via clique-sums of order
at most $3$~\cite{Die2017}, arbitrary $3$-clique-sums do not preserve
known treewidth-$2$ quotient structures, as illustrated by the graphs
containing $K_{3,t}$ above. Our proof instead works directly from
excluded-$K_5$ models and Menger's theorem, without appealing to
Wagner's theorem.

The rest of the paper is organized as follows. In
Section~\ref{sec:prelim} we review definitions and establish preliminary
lemmas on clique gluing and vertex-block incidence trees. In
Section~\ref{sec:local} we prove a local structural dichotomy for
$K_5$-minor-free graphs around a root edge. In
Section~\ref{sec:reduction} we combine this dichotomy with an exterior
reachability invariant to bound all residual local connectivities. In
Section~\ref{sec:mainproof} we prove Theorem~\ref{thm:main}, and in
Section~\ref{sec:concluding} we record two open questions.

\section{Preliminaries}\label{sec:prelim}

For a graph $G$, let $V(G)$ and $E(G)$ denote its vertex set and edge
set, respectively; the \emph{order} of $G$ is $|V(G)|$. A graph $H$ is a
\emph{subgraph} of $G$, written $H\subseteq G$, if $V(H)\subseteq V(G)$
and $E(H)\subseteq E(G)$. The \emph{union} of two graphs $H_1$ and $H_2$
is $H_1\cup H_2=(V(H_1)\cup V(H_2),E(H_1)\cup E(H_2))$, and $H_1,H_2$
are \emph{vertex-disjoint} if $V(H_1)\cap V(H_2)=\varnothing$. For
$X\subseteq V(G)$, let $G[X]$ denote the subgraph induced by $X$, and
write $G-X=G[V(G)\setminus X]$, abbreviated to $G-v$ when $X=\{v\}$. A
graph is \emph{connected} if it is nonempty and any two of its vertices
are joined by a path; its maximal connected subgraphs are its
\emph{connected components} (or simply \emph{components}).

For $X\subseteq V(G)$, define the \emph{external neighbourhood} and
\emph{closed neighbourhood} of $X$ by
\[
  N_G(X)=\{u\in V(G)\setminus X:u\text{ has a neighbour in }X\},
  \qquad N_G[X]=X\cup N_G(X).
\]
For $v\in V(G)$, write $N_G(v)=N_G(\{v\})$, $N_G[v]=N_G[\{v\}]$ and
$d_G(v)=|N_G(v)|$. For $A,B\subseteq V(G)$, let $E_G(A,B)$ denote the
set of edges of $G$ with one end in $A$ and the other in $B$; we say
that $A$ and $B$ are \emph{adjacent} if $E_G(A,B)\ne\varnothing$. A set
of vertices is \emph{independent} if its vertices are pairwise
nonadjacent, and a \emph{clique} if its vertices are pairwise adjacent
(allowing the empty set and singletons). A graph is \emph{bipartite}
with \emph{bipartition} $(A,B)$ if its vertex set partitions into two
independent sets $A$ and $B$. For $m,s,t\ge 1$, we write $K_m$ for the
complete graph on $m$ vertices (a \emph{triangle} when $m=3$) and
$K_{s,t}$ for the complete bipartite graph with parts of sizes $s$ and
$t$ (a \emph{star} when $s=1$).

A \emph{walk} in $G$ is a sequence $(w_0,\ldots,w_r)$ ($r\ge 0$) of
vertices with $w_jw_{j+1}\in E(G)$ for $0\le j<r$; every walk between
two vertices contains a path between them. A \emph{path}
$P=(v_0,\ldots,v_{\ell-1})$ ($\ell\ge 1$) has distinct vertices
$v_0,\ldots,v_{\ell-1}$ and edges $v_jv_{j+1}$ ($0\le j<\ell-1$), with
endvertices $v_0$ and $v_{\ell-1}$; single-vertex paths are allowed. A
path $P\subseteq G$ is \emph{induced} in $G$ if $E(P)=E(G[V(P)])$. For
$0\le a\le b\le\ell-1$, let $P[v_a,v_b]=(v_a,\ldots,v_b)$ denote the
subpath of $P$ from $v_a$ to $v_b$. A \emph{cycle} ($\ell\ge 3$) is
obtained from a path $(v_0,\ldots,v_{\ell-1})$ by adding the edge
$v_{\ell-1}v_0$. A \emph{tree} is a connected acyclic graph, and a
\emph{leaf} of a tree $\mathcal{T}$ is a vertex $u\in V(\mathcal{T})$
with $d_{\mathcal{T}}(u)=1$. For every nonempty subset
$T\subseteq V(\mathcal{T})$, the union of the unique paths in
$\mathcal{T}$ between pairs of vertices in $T$ is the unique minimal
subtree of $\mathcal{T}$ containing $T$, and every leaf of this minimal
subtree belongs to $T$.

For subsets $A,B\subseteq V(H)$ of a graph $H$, an \emph{$(A,B)$-path}
in $H$ is a path $(v_0,\ldots,v_{\ell-1})\subseteq H$ with $v_0\in A$
and $v_{\ell-1}\in B$ (allowing $(v_0)$ when $v_0\in A\cap B$). A subset
$Z\subseteq V(H)$ \emph{separates} $A$ from $B$ in $H$ if $H-Z$ contains
no $(A\setminus Z,B\setminus Z)$-path. Given $X,Y\subseteq V(G)$ and an
induced subgraph $C\subseteq G-(X\cup Y)$, put
$A_X=N_G(X)\cap V(C)$ and $A_Y=N_G(Y)\cap V(C)$, and define
$\kappa_G(X,C,Y)$ to be the maximum number of pairwise vertex-disjoint
$(A_X,A_Y)$-paths in $C$. By Menger's theorem~\cite{Die2017},
$\kappa_G(X,C,Y)$ equals the minimum size of a subset $Z\subseteq V(C)$
separating $A_X$ from $A_Y$ in $C$. When $X=\{x\}$ or $Y=\{y\}$, we
write $\kappa_G(x,C,Y)$ or $\kappa_G(x,C,y)$.

A graph $M$ is a \emph{minor} of $G$, written $M\preceq G$, if $G$
contains an \emph{$M$-model}, namely a family $\{B_v:v\in V(M)\}$ of
pairwise disjoint nonempty subsets of $V(G)$ such that $G[B_v]$ is
connected for every $v\in V(M)$ and $E_G(B_u,B_v)\ne\varnothing$ for
every edge $uv\in E(M)$. We say that $G$ is \emph{$M$-minor-free} if
$M\npreceq G$; minor containment is transitive. A class of graphs is
\emph{minor-closed} if every minor of a graph in the class also belongs
to the class, and \emph{proper} if it does not contain all graphs. Given
pairwise disjoint nonempty subsets $U_1,\ldots,U_r\subseteq V(G)$ such
that each $G[U_j]$ is connected, \emph{contracting} $U_1,\ldots,U_r$
into new vertices $q_1,\ldots,q_r$ yields the simple graph $M$ on
$(V(G)\setminus\bigcup_{j=1}^r U_j)\cup\{q_1,\ldots,q_r\}$, with natural
surjection $\pi:V(G)\to V(M)$ sending each $U_j$ to $q_j$ and fixing all
other vertices, in which distinct vertices $a,b\in V(M)$ are adjacent if
and only if $E_G(\pi^{-1}(a),\pi^{-1}(b))\ne\varnothing$. Clearly
$M\preceq G$. Moreover, the image under $\pi$ of any walk in $G$ gives
a walk in $M$ (after suppressing consecutive repetitions), so $M$ is
connected whenever $G$ is connected; conversely, for every connected
subgraph $H'\subseteq M$, the inverse image $\pi^{-1}(V(H'))$ induces a
connected subgraph of $G$.

For a nonempty graph $H$, a \emph{tree-decomposition} of $H$ is a pair
$(\mathcal{T},\{W_t\}_{t\in V(\mathcal{T})})$, where $\mathcal{T}$ is a
tree and $W_t\subseteq V(H)$ for each $t\in V(\mathcal{T})$, such that
$\bigcup_{t\in V(\mathcal{T})}W_t=V(H)$, every edge $uv\in E(H)$
satisfies $\{u,v\}\subseteq W_t$ for some $t\in V(\mathcal{T})$, and
for every $v\in V(H)$ the set $\{t\in V(\mathcal{T}):v\in W_t\}$ induces
a nonempty connected subtree of $\mathcal{T}$. The \emph{width} of
$(\mathcal{T},\{W_t\}_{t\in V(\mathcal{T})})$ is
$\max_{t\in V(\mathcal{T})}|W_t|-1$, and the \emph{treewidth} $\tw(H)$
is the minimum width over all tree-decompositions of $H$.

For graphs $H$ and $F$, the \emph{strong product} $H\boxtimes F$ has
vertex set $V(H)\times V(F)$, where distinct vertices $(h_1,f_1)$ and
$(h_2,f_2)$ are adjacent if and only if $h_1\in N_H[h_2]$ and
$f_1\in N_F[f_2]$. For $m\ge 1$, the graph $H\boxtimes K_m$ is called an
\emph{$m$-blow-up} of $H$. For a nonempty graph $G$, a \emph{partition}
of $V(G)$ is a family $\mathcal{P}$ of pairwise disjoint nonempty
subsets of $V(G)$ (called \emph{parts}) with union $V(G)$; its
\emph{width} is $\max_{P\in\mathcal{P}}|P|$. The \emph{quotient graph}
$G/\mathcal{P}$ has vertex set $\mathcal{P}$, with distinct parts
$P,P'\in\mathcal{P}$ adjacent if and only if $E_G(P,P')\ne\varnothing$.

\begin{observation}[{\cite[Observation~8]{ISW24}}]\label{obs:quotient}
Let $G$ be a nonempty graph and $m\ge 1$ be an integer. If $V(G)$ admits
a partition $\mathcal{P}$ of width at most $m$ and $H=G/\mathcal{P}$,
then $G$ is isomorphic to a subgraph of $H\boxtimes K_m$.
\end{observation}

\begin{proof}
For each part $P\in\mathcal{P}$, choose an injection
$\phi_P:P\to V(K_m)$. The map sending each $v\in P$ ($P\in\mathcal{P}$)
to $(P,\phi_P(v))$ is an injection $V(G)\to V(H\boxtimes K_m)$ that
preserves adjacency, so $G$ is isomorphic to a subgraph of
$H\boxtimes K_m$.
\end{proof}

\begin{lemma}\label{lem:clique-gluing}
Let $H_0,\ldots,H_t$ be nonempty graphs of treewidth at most $2$.
Suppose that for each $1\le i\le t$, the set
$V(H_i)\cap V(H_0\cup\cdots\cup H_{i-1})$ is a clique of size at most
$2$ in both $H_i$ and $H_0\cup\cdots\cup H_{i-1}$. Then
$\tw(H_0\cup\cdots\cup H_t)\le 2$.
\end{lemma}

\begin{proof}
By the definition of a tree-decomposition, every clique of size at most
$2$ (empty set, vertex, or edge) of a nonempty graph is contained in at
least one bag of each of its tree-decompositions. By induction on $t$
(the case $t=0$ being immediate), choose width-$2$ tree-decompositions
of $H_0\cup\cdots\cup H_{t-1}$ and of $H_t$, and add an edge between a
bag of each containing the clique
$V(H_t)\cap V(H_0\cup\cdots\cup H_{t-1})$. Every edge of the union is
covered, the bags containing any vertex form a connected subtree, and no
bag increases in size.
\end{proof}

A \emph{cut-vertex} of a connected graph $H$ is a vertex $v\in V(H)$
such that $H-v$ is disconnected, and $H$ is \emph{$2$-connected} if
$|V(H)|\ge 3$ and $H$ is connected with no cut-vertex. For a connected
graph $M$ with $|V(M)|\ge 2$, a \emph{block} of $M$ is a maximal
connected subgraph $B\subseteq M$ having no cut-vertex of its own; let
$\mathcal{B}_M$ denote the set of blocks of $M$ (with
$V(M)\cap\mathcal{B}_M=\varnothing$). Because contracted terminals in
Section~\ref{sec:local} need not be cut-vertices, we define $\BC(M)$ to
be the bipartite graph with bipartition $(V(M),\mathcal{B}_M)$ in which
$v\in V(M)$ and $B\in\mathcal{B}_M$ are adjacent if and only if
$v\in V(B)$. This graph is obtained from the standard block-cut tree
of $M$~\cite{Die2017} by attaching each non-cut-vertex as a leaf to the
unique block containing it, and satisfies the following properties.

\begin{lemma}\label{lem:BC-tree}
Let $M$ be a connected graph with $|V(M)|\ge 2$. Then:
\begin{enumerate}
\item[\textup{(1)}] $\BC(M)$ is a tree, every block $B\in\mathcal{B}_M$
satisfies $|V(B)|\ge 2$, and any two distinct blocks share at most one
vertex;
\item[\textup{(2)}] for every $U_0\subseteq V(M)$, any two vertices of
$V(M)\setminus U_0$ separated by $U_0$ in $\BC(M)$ are also separated by
$U_0$ in $M$; moreover, for every $v\in V(M)$, the map
$\mathcal{K}\mapsto V(\mathcal{K})\cap V(M)$ is a bijection from the set
of components of $\BC(M)-v$ onto the set of vertex sets of components
of $M-v$.
\end{enumerate}
\end{lemma}

\begin{proof}
(1) Since $M$ is connected and $|V(M)|\ge 2$, every vertex lies in an
edge, and every edge induces a cut-vertex-free subgraph $K_2$ that
extends to a block. Hence $|V(B)|\ge 2$ for every $B\in\mathcal{B}_M$,
each edge $xy\in E(M)$ gives a path $(x,B,y)$ in $\BC(M)$, and $\BC(M)$
is connected.

Suppose to the contrary that $\BC(M)$ contains a cycle
$(v_1,B_1,v_2,\ldots,v_\ell,B_\ell,v_1)$ with $\ell\ge 2$, distinct
$v_1,\ldots,v_\ell\in V(M)$ and distinct
$B_1,\ldots,B_\ell\in\mathcal{B}_M$. Put
$B^*=\bigcup_{r=1}^\ell B_r$. Since $B_1$ and $B_2$ are distinct maximal
cut-vertex-free connected subgraphs, $B_2\not\subseteq B_1$, so $B^*$
strictly contains $B_1$. For any $u\in V(B^*)$, each $B_r-u$ is nonempty
and connected (as $|V(B_r)|\ge 2$ and $B_r$ has no cut-vertex), and $u$
equals at most one $v_i$. Relabelling cyclically so that
$u\notin\{v_2,\ldots,v_\ell\}$, we have
$v_r\in V(B_{r-1}-u)\cap V(B_r-u)$ for $2\le r\le\ell$, so
$B^*-u=\bigcup_{r=1}^\ell(B_r-u)$ is connected. Thus $B^*$ has no
cut-vertex, contradicting the maximality of $B_1$. Hence $\BC(M)$ is a
tree; in particular, it contains no $4$-cycle, so distinct blocks share
at most one vertex.

(2) For any $U_0\subseteq V(M)$, every edge $uw\in E(M-U_0)$ lies in
some block $B\in\mathcal{B}_M$ and yields the path $(u,B,w)$ in
$\BC(M)-U_0$, so every walk in $M-U_0$ lifts to a walk in $\BC(M)-U_0$.
This proves the first assertion.

Now fix $v\in V(M)$. Every $u\in V(M)\setminus\{v\}$ belongs to at least
one block $B\in\mathcal{B}_M$ and hence has a neighbour in $\BC(M)-v$
belonging to the same component of $\BC(M)-v$ as $u$. Thus each
component $\mathcal{K}$ of $\BC(M)-v$ contains a block
$B\in\mathcal{B}_M$; as $|V(B)|\ge 2$, the set
$V(\mathcal{K})\cap V(M)$ contains $V(B)\setminus\{v\}\ne\varnothing$.
The sets $V(\mathcal{K})\cap V(M)$ therefore partition
$V(M)\setminus\{v\}$ into nonempty subsets, between which no edge of
$M-v$ can pass by the first assertion with $U_0=\{v\}$. For each
component $\mathcal{K}$, the subgraph
$H_{\mathcal{K}}=\bigcup_{B\in V(\mathcal{K})\cap\mathcal{B}_M}(B-v)$
satisfies $V(H_{\mathcal{K}})=V(\mathcal{K})\cap V(M)$ and is connected,
because each $B-v$ is nonempty and connected and consecutive blocks
along any path in $\mathcal{K}$ share a vertex of
$V(\mathcal{K})\cap V(M)$. Hence the sets $V(\mathcal{K})\cap V(M)$ are
precisely the vertex sets of the components of $M-v$.
\end{proof}

\begin{lemma}\label{lem:terminal-lifting}
Let $C$ be a connected graph, let $A,B\subseteq V(C)$, and let
$\mathcal{Q}=\{Q_1,\ldots,Q_m\}$ be a maximum family of pairwise
vertex-disjoint $(A,B)$-paths in $C$, where $m\ge 2$. Let $M$ be obtained
from $C$ by contracting $V(Q_1),\ldots,V(Q_m)$ into $q_1,\ldots,q_m$,
and let $\mathcal{T}_M$ be the minimal subtree of $\BC(M)$ containing
$T=\{q_1,\ldots,q_m\}$. For $R\subseteq T$, put
$U=\bigcup_{q_j\in R}V(Q_j)$. Then for each component $D$ of $C-U$:
\begin{enumerate}
\item[\textup{(1)}] the terminals $q_j$ with $Q_j\subseteq D$ lie in a
single component of $\mathcal{T}_M-R$;
\item[\textup{(2)}] if at most $h$ paths of $\mathcal{Q}$ lie in $D$,
then $D$ contains at most $h$ pairwise vertex-disjoint
$(A\cap V(D),B\cap V(D))$-paths.
\end{enumerate}
\end{lemma}

\begin{proof}
Since $m\ge 2$, we have $|V(M)|\ge m\ge 2$, so $\BC(M)$ is defined. Let
$\pi:V(C)\to V(M)$ be the contraction map, so $\pi^{-1}(R)=U$. Every
$Q_j$ with $q_j\notin R$ is connected and disjoint from $U$, hence lies
in a single component of $C-U$. If $Q_a,Q_b\subseteq D$, then a path in
$D$ between $V(Q_a)$ and $V(Q_b)$ avoids $U$ and projects under $\pi$ to
a walk in $M-R$ between $q_a$ and $q_b$. By Lemma~\ref{lem:BC-tree}(2),
$q_a$ and $q_b$ lie in the same component of $\BC(M)-R$; since
$\mathcal{T}_M$ is a subtree of the tree $\BC(M)$ containing $q_a$ and
$q_b$, the unique $(q_a,q_b)$-path in $\BC(M)$ lies in
$\mathcal{T}_M-R$. This proves~(1).

For~(2), suppose that $r\le h$ paths of $\mathcal{Q}$ lie in $D$. The
remaining $m-r$ paths of $\mathcal{Q}$ are disjoint from $D$, so if $D$
contained $h+1$ pairwise vertex-disjoint $(A\cap V(D),B\cap V(D))$-paths,
replacing those $r$ paths by these $h+1$ paths would yield $m-r+h+1>m$
pairwise vertex-disjoint $(A,B)$-paths in $C$, contradicting the
maximality of $\mathcal{Q}$.
\end{proof}

\section{Local structure of \texorpdfstring{$K_5$}{K5}-minor-free graphs}\label{sec:local}

In this section we establish a local structural dichotomy for a
$K_5$-minor-free graph around an edge $xy$. We begin with three
elementary consequences of excluding a $K_5$ minor.

Throughout Lemmas~\ref{lem:one-sided}--\ref{lem:dead-barrier}, let $G$ be
a $K_5$-minor-free graph with $xy\in E(G)$ such that $C=G-x-y$ is
connected, and let $Q=(u_0,\ldots,u_{L-1})$ be a path in $C$ with
$u_0\in N_G(x)$ and $u_{L-1}\in N_G(y)$. Let $D_1,\ldots,D_k$ be
distinct components of $C-V(Q)$, each adjacent in $G$ to both $x$ and
$y$. Since $C$ is connected, each $D_r$ has a nonempty attachment set
$S_r=N_C(V(D_r))\cap V(Q)$ on $Q$; put
$\alpha_r=\min\{j:u_j\in S_r\}$ and $\beta_r=\max\{j:u_j\in S_r\}$.

\begin{lemma}\label{lem:one-sided}
Suppose $\alpha_r<\beta_r$ for some $r\in\{1,\ldots,k\}$. There are no
distinct $a,b\in\{1,\ldots,k\}\setminus\{r\}$ such that $u_\ell\in S_a$
and $u_q\in S_b$ for some $\ell\le\alpha_r$ and $q\ge\alpha_r+1$.
Likewise, there are no distinct $a,b\in\{1,\ldots,k\}\setminus\{r\}$
such that $u_\ell\in S_a$ and $u_q\in S_b$ for some $\ell\le\beta_r-1$
and $q\ge\beta_r$.
\end{lemma}

\begin{proof}
Suppose to the contrary that the first configuration occurs, and put
\[
  B_1=\{x\}\cup V(D_b),~~B_2=\{y\}\cup V(D_a),~~B_3=\{u_0,\ldots,u_{\alpha_r}\},
\]
\[
  B_4=\{u_{\alpha_r+1},\ldots,u_{L-1}\},~~B_5=V(D_r).
\]
These five sets are pairwise disjoint and induce connected subgraphs of
$G$. The edge $xy$ joins $B_1$ to $B_2$. The set $B_1$ is adjacent to
$B_3,B_4,B_5$ via $xu_0$, $u_q\in S_b\cap B_4$, and an edge between $x$
and $V(D_r)$, respectively; similarly, $B_2$ is adjacent to
$B_3,B_4,B_5$ via $u_\ell\in S_a\cap B_3$, $yu_{L-1}$, and an edge
between $y$ and $V(D_r)$, respectively. Finally,
$u_{\alpha_r}u_{\alpha_r+1}$ joins $B_3$ to $B_4$, while
$u_{\alpha_r}\in S_r\cap B_3$ and $u_{\beta_r}\in S_r\cap B_4$ join
$B_5$ to $B_3$ and $B_4$. Thus $\{B_1,\ldots,B_5\}$ is a $K_5$-model in
$G$, a contradiction. Reversing $Q$ and exchanging $x$ and $y$ gives the
second assertion.
\end{proof}

\begin{lemma}\label{lem:interior}
Suppose $\alpha_r<\beta_r$ for some $r\in\{1,\ldots,k\}$. There are no
distinct $a,b\in\{1,\ldots,k\}\setminus\{r\}$ such that
$u_{p_1}\in S_a$ and $u_{p_2}\in S_b$ with
$\alpha_r<p_1<p_2<\beta_r$.
\end{lemma}

\begin{proof}
Suppose to the contrary that such $a,b$ exist, and put
\[B_1=\{x\}, ~~B_2=\{y\}, ~~B_3=V(D_r)\cup\{u_{\alpha_r},u_{\beta_r}\},
\]
\[B_4=V(D_a)\cup\{u_{\alpha_r+1},\ldots,u_{p_2-1}\}, ~~ B_5=V(D_b)\cup\{u_{p_2},\ldots,u_{\beta_r-1}\}.
\]
Since $u_{\alpha_r},u_{\beta_r}\in S_r$,
$u_{p_1}\in S_a\cap\{u_{\alpha_r+1},\ldots,u_{p_2-1}\}$ and
$u_{p_2}\in S_b$, these five sets are pairwise disjoint and induce
connected subgraphs of $G$. Moreover, $xy\in E(G)$, both $x$ and $y$ are
adjacent to each of $V(D_r),V(D_a),V(D_b)$, and the edges
$u_{\alpha_r}u_{\alpha_r+1}$, $u_{p_2-1}u_{p_2}$,
$u_{\beta_r-1}u_{\beta_r}$ join $B_3,B_4,B_5$ pairwise. This yields a
$K_5$-model in $G$, a contradiction.
\end{proof}

\begin{lemma}\label{lem:dead-barrier}
Suppose $1\le p\le L-2$ and three distinct indices
$a,b,c\in\{1,\ldots,k\}$ satisfy $u_\ell\in S_a$, $u_p\in S_b$ and
$u_q\in S_c$ with $\ell<p<q$. Then no component $W$ of $C-V(Q)$ distinct
from $D_a,D_b,D_c$ is adjacent to both $u_h$ and $u_j$ for any $h<p<j$.
\end{lemma}

\begin{proof}
Suppose to the contrary that such a component $W$ exists. Put
$h^*=\max\{h,\ell\}$ and $j^*=\min\{j,q\}$, so
$0\le h,\ell\le h^*<p<j^*\le j,q\le L-1$, and define
\[
B_1=\{x\}\cup V(D_c), ~~B_2=\{y\}\cup V(D_a), ~~B_3=\{u_0,\ldots,u_{h^*}\}\cup V(W),
\]
\[
B_4=\{u_{j^*},\ldots,u_{L-1}\}, ~~B_5=\{u_{h^*+1},\ldots,u_{j^*-1}\}\cup V(D_b).
\]
Since $u_h\in\{u_0,\ldots,u_{h^*}\}$ and
$u_p\in\{u_{h^*+1},\ldots,u_{j^*-1}\}$, these five sets are pairwise
disjoint and induce connected subgraphs of $G$. The set $B_1$ is
adjacent to $B_2,B_3,B_4,B_5$ via $xy$, $xu_0$, $u_q\in S_c\cap B_4$,
and an edge between $x$ and $V(D_b)$, respectively; $B_2$ is adjacent to
$B_3,B_4,B_5$ via $u_\ell\in S_a\cap B_3$, $yu_{L-1}$, and an edge
between $y$ and $V(D_b)$, respectively. Finally, $W$ is adjacent to
$u_j\in B_4$, while $u_{h^*}u_{h^*+1}$ and $u_{j^*-1}u_{j^*}$ join $B_5$
to $B_3$ and $B_4$. Thus $\{B_1,\ldots,B_5\}$ is a $K_5$-model in $G$, a
contradiction.
\end{proof}

\begin{theorem}\label{thm:blockcut}
Let $\mu\ge 2$ be an integer, let $G$ be a $K_5$-minor-free graph, and
let $xy\in E(G)$ be an edge such that $C=G-x-y$ is connected. Put
$A_x=N_G(x)\cap V(C)$ and $A_y=N_G(y)\cap V(C)$, and suppose
$m=\kappa_G(x,C,y)\ge 5\mu$. Then at least one of the following holds:
\begin{enumerate}
\item[\textup{(A)}] there exists a vertex $u\in V(C)$ such that at least
two components of $C-u$ intersect $A_y$, and every component $D$ of
$C-u$ satisfies $|V(D)|\le |V(C)|-1-\mu$;
\item[\textup{(B)}] there exists a nonempty subset $\Delta S\subseteq V(C)$
with $|N_C[\Delta S]|\le |V(C)|/\mu$ such that every component of
$C[\Delta S]$ intersects $A_y$, and every component $D$ of $C-\Delta S$
satisfies $\kappa_G(x,D,y)\le 4\mu-1$.
\end{enumerate}
\end{theorem}

\begin{proof}
Choose a maximum-size family $\mathcal{Q}=\{Q_1,\ldots,Q_m\}$
($m\ge 5\mu\ge 10$) of pairwise vertex-disjoint $(A_x,A_y)$-paths in $C$
minimizing $\sum_{j=1}^m|V(Q_j)|$. Observe that any vertex $u\in V(C)$
for which at least two components of $C-u$ contain intact paths of
$\mathcal{Q}$ and every component of $C-u$ misses at least $\mu$ intact
paths of $\mathcal{Q}$ satisfies~(A): each intact path intersects $A_y$,
and at least $\mu$ pairwise disjoint nonempty paths of $\mathcal{Q}$ lie
in $V(C)\setminus(\{u\}\cup V(D))$ for every component $D$ of $C-u$.

Let $M$ ($|V(M)|\ge m\ge 10$) be the connected graph obtained from $C$ by
contracting $V(Q_1),\ldots,V(Q_m)$ into terminals $q_1,\ldots,q_m$, with
contraction map $\pi:V(C)\to V(M)$. Put $T=\{q_1,\ldots,q_m\}$, and let
$\mathcal{T}_M$ be the minimal subtree of $\BC(M)$ containing $T$.

\begin{claim}\label{clm:block-deg2}
Every block node $B\in V(\mathcal{T}_M)\cap\mathcal{B}_M$ satisfies
$d_{\mathcal{T}_M}(B)=2$.
\end{claim}

\begin{claimproof}
Since every leaf of $\mathcal{T}_M$ belongs to $T\subseteq V(M)$, we
have $d_{\mathcal{T}_M}(B)\ge 2$. Suppose to the contrary that $B$ has
three distinct neighbours $w_1,w_2,w_3$ in $\mathcal{T}_M$. Then
$|V(B)|\ge 3$, so $B$ is $2$-connected. Let $P$ be a $(w_1,w_2)$-path in
$B-w_3$. Because $|V(P)|\ge 2$ and $B-v$ is connected for every
$v\in V(B-w_3)$, no single vertex of $B-w_3$ separates $N_B(w_3)$ from
$V(P)$ in $B-w_3$. Hence Menger's theorem applied in $B-w_3$ yields two
vertex-disjoint $(N_B(w_3),V(P))$-paths, which extend from $w_3$ to two
paths $R_1,R_2$ meeting $P$ only at distinct endvertices
$z_1,z_2\in V(P)$. Relabelling if necessary so that $z_1$ precedes $z_2$
along $P$ from $w_1$ to $w_2$, put
\[
  Z_1=V(P[w_1,z_1]),\quad
  Z_2=V(P[z_1,w_2])\setminus\{z_1\},\quad
  Z_3=\bigl(V(R_1)\setminus\{z_1\}\bigr)\cup
      \bigl(V(R_2)\setminus\{z_2\}\bigr).
\]
Then $Z_1,Z_2,Z_3$ are pairwise disjoint, induce connected subgraphs of
$B$ containing $w_1,w_2,w_3$, respectively, and are pairwise adjacent.

In the tree $\BC(M)$, every vertex of $V(B)$ is adjacent to $B$, so the
components $\mathcal{K}_1,\mathcal{K}_2,\mathcal{K}_3$ of $\BC(M)-B$
containing $w_1,w_2,w_3$ are distinct and satisfy
$V(\mathcal{K}_c)\cap V(B)=\{w_c\}$ for $c\in\{1,2,3\}$. Since the edge
$Bw_c$ belongs to the minimal subtree $\mathcal{T}_M$, each
$\mathcal{K}_c$ contains a terminal $q_{j_c}\in T$. Moreover, because
$\mathcal{K}_c$ is connected and each block in
$V(\mathcal{K}_c)\cap\mathcal{B}_M$ is a connected subgraph of $M$, the
induced subgraph $M[V(\mathcal{K}_c)\cap V(M)]$ is connected and meets
$V(B)$ only at $w_c$; hence it contains a $(w_c,q_{j_c})$-path $P_c$
with $V(P_c)\cap V(B)=\{w_c\}$. Thus the sets $U_c=Z_c\cup V(P_c)$
($c=1,2,3$) are pairwise disjoint, induce connected subgraphs of $M$,
are pairwise adjacent, and satisfy $q_{j_c}\in U_c$. Their inverse
images $\pi^{-1}(U_1),\pi^{-1}(U_2),\pi^{-1}(U_3)$ are pairwise
disjoint, connected and pairwise adjacent in $C$, and each contains
$V(Q_{j_c})$ and is therefore adjacent in $G$ to both $x$ and $y$.
Together with $\{x\}$ and $\{y\}$ (adjacent via $xy$), they form a
$K_5$-model in $G$, a contradiction.
\end{claimproof}

Assume henceforth that~(A) does not hold.

\begin{claim}\label{clm:branching}
Let $q_i\in T$ satisfy $k=d_{\mathcal{T}_M}(q_i)\ge 3$, and let
$w_1,\ldots,w_k$ be the numbers of terminals of $T\setminus\{q_i\}$ in
the $k$ components of $\mathcal{T}_M-q_i$. Then
\[
  \sum_{r=1}^k\min\{w_r,\mu\}\le 2\mu-1;
\]
in particular, at most one $w_r$ is at least $\mu$.
\end{claim}

\begin{claimproof}
Note that if two weights are at least $\mu$, then
$\sum_{r=1}^k\min\{w_r,\mu\}\ge 2\mu+1$ since $k\ge 3$ and each
$w_r\ge 1$. Suppose to the contrary that
$\widehat{W}=\sum_{r=1}^k\widehat{w}_r\ge 2\mu$, where
$\widehat{w}_r=\min\{w_r,\mu\}$. Since $\widehat{w}_r\le\mu$, we have
\begin{equation}\label{eq:other-weight}
  \sum_{s\ne r}w_s\ge\widehat{W}-\widehat{w}_r\ge\mu
  \qquad(1\le r\le k).
\end{equation}

Since an edge of $\BC(M)$ at $q_i$ lies in the minimal subtree
$\mathcal{T}_M$ if and only if its component in $\BC(M)-q_i$ intersects
$T\setminus\{q_i\}$, Lemma~\ref{lem:BC-tree}(2) and the definition of
$\pi$ match the $k$ components of $\mathcal{T}_M-q_i$ bijectively with
the $k$ components $D_1,\ldots,D_k$ of $C-V(Q_i)$ that contain paths of
$\mathcal{Q}\setminus\{Q_i\}$, where $D_r$ contains $w_r\ge 1$ such
paths (and is therefore adjacent in $G$ to both $x$ and $y$). Write
$Q_i=(u_0,\ldots,u_{L-1})$ with $u_0\in A_x$ and $u_{L-1}\in A_y$; by
the minimality of $\sum_{j=1}^m|V(Q_j)|$, the path $Q_i$ is induced in
$C$. Put $S_r=N_C(V(D_r))\cap V(Q_i)$,
$\alpha_r=\min\{t:u_t\in S_r\}$ and $\beta_r=\max\{t:u_t\in S_r\}$. For
$0\le p<L$, define
\[
  \sigma(p)=\sum_{S_r=\{u_p\}}\widehat{w}_r.
\]

We first show that $\sigma(p)\le\mu-1$ for every $0\le p<L$. Suppose
instead that $\sigma(p)\ge\mu$. Deleting $u_p$ from $C$ leaves all $m-1$
paths of $\mathcal{Q}\setminus\{Q_i\}$ intact. Every $D_r$ with
$S_r=\{u_p\}$ has $N_C(V(D_r))=\{u_p\}$ and thus becomes a component of
$C-u_p$, which by~\eqref{eq:other-weight} misses
$\sum_{s\ne r}w_s\ge\mu$ intact paths of $\mathcal{Q}$. Every other
component of $C-u_p$ is disjoint from
$\bigcup_{S_r=\{u_p\}}V(D_r)$ and therefore misses at least
$\sum_{S_r=\{u_p\}}w_r\ge\sigma(p)\ge\mu$ intact paths. Moreover,
choosing $r_0$ with $S_{r_0}=\{u_p\}$ and $s\ne r_0$
(using~\eqref{eq:other-weight}), $D_{r_0}$ and the component of $C-u_p$
containing $D_s$ are distinct components containing intact paths. This
yields~(A), a contradiction. Hence
\begin{equation}\label{eq:singleton-cap}
  \sigma(p)\le\mu-1\qquad(0\le p<L).
\end{equation}

Next, fix any $r\in\{1,\ldots,k\}$ with $\alpha_r<\beta_r$. We claim
that either $\beta_s\le\alpha_r$ for all $s\ne r$, or
$\alpha_s\ge\beta_r$ for all $s\ne r$. First suppose that some $s\ne r$
satisfies $u_p\in S_s$ with $\alpha_r<p<\beta_r$. By
Lemmas~\ref{lem:one-sided} and~\ref{lem:interior}, every
$t\notin\{r,s\}$ satisfies $S_t=\{u_p\}$; since $k\ge 3$, such a $t$
exists, and exchanging $s$ and $t$ gives $S_s=\{u_p\}$ as well. Then
$S_t=\{u_p\}$ for all $t\ne r$, giving
$\sigma(p)=\widehat{W}-\widehat{w}_r\ge\mu$, contrary
to~\eqref{eq:singleton-cap}. Hence
$S_s\cap\{u_{\alpha_r+1},\ldots,u_{\beta_r-1}\}=\varnothing$ for all
$s\ne r$. If some $s\ne r$ has $u_\ell\in S_s$ with $\ell\le\alpha_r$
and some $t\ne r$ has $u_q\in S_t$ with $q\ge\beta_r\ge\alpha_r+1$, then
$s\ne t$ contradicts Lemma~\ref{lem:one-sided} directly, while if $s=t$
then picking $t'\notin\{r,s\}$ (as $k\ge 3$) gives some
$u_{p'}\in S_{t'}$ with $p'\le\alpha_r$ or $p'\ge\beta_r$, again
contradicting Lemma~\ref{lem:one-sided}. This proves the claim.

Relabel $D_1,\ldots,D_k$ so that for each $1\le r<k$, either
$\alpha_r<\alpha_{r+1}$, or $\alpha_r=\alpha_{r+1}$ and
$\beta_r\le\beta_{r+1}$. For any $r$ with $\alpha_r<\beta_r$, if $r>1$
then $\alpha_1\le\alpha_r<\beta_r$ forces $\beta_s\le\alpha_r$ for all
$s\ne r$, whereas if $r<k$ then the ordering between $r$ and $k$
precludes $\beta_k\le\alpha_r$ and thus forces $\alpha_s\ge\beta_r$ for
all $s\ne r$. Consequently, no index $2\le r\le k-1$ can satisfy
$\alpha_r<\beta_r$, so every $2\le r\le k-1$ is a singleton
$S_r=\{u_{p_r}\}$; moreover, $\beta_1\le p_2$ (whether
$\alpha_1<\beta_1$ or $\alpha_1=\beta_1$) and $p_{k-1}\le\alpha_k$, so
\[
  \alpha_1\le\beta_1\le p_2\le\cdots\le p_{k-1}\le\alpha_k\le\beta_k.
\]

Let $\ell_1<\cdots<\ell_t$ ($t\ge 1$) be all indices
$p\in\{0,\ldots,L-1\}$ with $\sigma(p)\ge 1$. Put
$w^-=\widehat{w}_1$ if $\alpha_1<\beta_1$ and $w^-=0$ otherwise;
similarly, put $w^+=\widehat{w}_k$ if $\alpha_k<\beta_k$ and $w^+=0$
otherwise. Note that $\alpha_1<\beta_1$ implies
$\alpha_1<\beta_1\le\ell_1$, while $\alpha_k<\beta_k$ implies
$\ell_t\le\alpha_k<\beta_k$. Hence for every $j\in\{1,\ldots,t\}$, the
set $\{1,\ldots,k\}$ partitions into $\{r:\alpha_r<\ell_j\}$ (all
satisfying $\beta_r\le\ell_j$), $\{r:S_r=\{u_{\ell_j}\}\}$, and
$\{r:\beta_r>\ell_j\}$ (all satisfying $\alpha_r\ge\ell_j$), with
respective $\widehat{w}$-sums
\[
  \sigma^-(\ell_j)=w^-+\sum_{c=1}^{j-1}\sigma(\ell_c),\qquad
  \sigma(\ell_j),\qquad
  \sigma^+(\ell_j)=\sum_{c=j+1}^t\sigma(\ell_c)+w^+,
\]
satisfying $\sigma^-(\ell_j)+\sigma(\ell_j)+\sigma^+(\ell_j)=\widehat{W}$.
Since $w^+\le\mu$ and $\widehat{W}\ge 2\mu$, we have
$\sigma^-(\ell_t)+\sigma(\ell_t)=\widehat{W}-w^+\ge\mu$. Let
$j\in\{1,\ldots,t\}$ be the least index such that
$\sigma^-(\ell_j)+\sigma(\ell_j)\ge\mu$, and set $p=\ell_j$. By the
minimality of $j$ (if $j>1$) or $\sigma^-(\ell_1)=w^-\le\mu$ (if $j=1$),
we have $\sigma^-(p)\le\mu$; moreover, $\sigma^-(p)\ge 1$ because
$\sigma(p)\le\mu-1$ by~\eqref{eq:singleton-cap}. It follows from $\widehat{W}\ge 2\mu$ and
$1\le\sigma(p)\le\mu-1$ that
$\sigma^+(p)=\widehat{W}-\sigma^-(p)-\sigma(p)\ge 1$ and
\[
  \sigma(p)+\sigma^+(p)=\widehat{W}-\sigma^-(p)\ge\mu,\qquad
  \sigma^-(p)+\sigma^+(p)=\widehat{W}-\sigma(p)\ge\mu+1.
\]

Since $\sigma^-(p),\sigma(p),\sigma^+(p)\ge 1$, there exist distinct
branches $D_a,D_b,D_c$ with $\alpha_a<p$ (and $\beta_a\le p$),
$S_b=\{u_p\}$, and $\beta_c>p$ (and $\alpha_c\ge p$); in particular,
$1\le p\le L-2$. Delete $u_p$ from $C$. Because $Q_i$ is induced, no
branch meets both $Q_i[u_0,u_{p-1}]$ and $Q_i[u_{p+1},u_{L-1}]$, and
Lemma~\ref{lem:dead-barrier} excludes any other component of $C-V(Q_i)$
adjacent to both subpaths, the subpaths $Q_i[u_0,u_{p-1}]$ and
$Q_i[u_{p+1},u_{L-1}]$ lie in distinct components $K^-$ and $K^+$ of
$C-u_p$. Here $K^-$ contains all branches with $\alpha_r<p$ (including
$D_a$) and misses at least $\sigma(p)+\sigma^+(p)\ge\mu$ intact paths;
$K^+$ contains all branches with $\beta_r>p$ (including $D_c$) and
misses at least $\sigma^-(p)+\sigma(p)\ge\mu$ intact paths; each branch
with $S_r=\{u_p\}$ is its own component of $C-u_p$ and misses at least
$\sigma^-(p)+\sigma^+(p)\ge\mu+1$ intact paths; and any remaining
component of $C-u_p$ contains no path of $\mathcal{Q}$ and misses
$m-1\ge\mu$ intact paths. Thus $u=u_p$ satisfies~(A), a contradiction.
\end{claimproof}

We now deduce~(B). Call an edge $e\in E(\mathcal{T}_M)$ \emph{heavy} if
both components of $\mathcal{T}_M-e$ contain at least $\mu$ terminals of
$T$. Note first that no non-terminal vertex
$u\in V(\mathcal{T}_M)\cap(V(M)\setminus T)$ can be incident with a
heavy edge, nor have all components of $\mathcal{T}_M-u$ containing at
most $m-\mu$ terminals: indeed, $u\notin T$ is not a leaf of
$\mathcal{T}_M$, so $d_{\mathcal{T}_M}(u)\ge 2$ and deleting $u$ from
$C$ leaves all $m$ paths of $\mathcal{Q}$ intact while separating at
least two of them by Lemma~\ref{lem:BC-tree}(2); since~(A) fails at $u$,
some component of $\mathcal{T}_M-u$ must contain at least $m-\mu+1$
terminals, leaving at most $\mu-1$ terminals in all other components of
$\mathcal{T}_M-u$ combined.

To see that at least one heavy edge exists, choose $v^*\in V(\mathcal{T}_M)$
minimizing the maximum number of terminals of $T$ among the components
of $\mathcal{T}_M-v^*$. If some component $\mathcal{K}$ of
$\mathcal{T}_M-v^*$ contained more than $m/2$ terminals, moving $v^*$ to
its neighbour in $\mathcal{K}$ would strictly decrease this maximum;
hence every component of $\mathcal{T}_M-v^*$ contains at most
$\lfloor m/2\rfloor\le m-\mu$ terminals (as $m\ge 5\mu$). By the
preceding paragraph, $v^*\notin V(M)\setminus T$. If
$v^*\in\mathcal{B}_M$, then $d_{\mathcal{T}_M}(v^*)=2$ by
Claim~\ref{clm:block-deg2}, so the two components of
$\mathcal{T}_M-v^*$ together contain $m$ terminals and each contains at
least $m-(m-\mu)=\mu$ terminals, making both edges incident with $v^*$
heavy. If $v^*=q_i\in T$, not all components of $\mathcal{T}_M-q_i$ can
contain at most $\mu-1$ terminals, as otherwise their terminal counts
sum to $m-1\ge 5\mu-1$, forcing $d_{\mathcal{T}_M}(q_i)\ge 3$ and
$\sum_r\min\{w_r,\mu\}=m-1\ge 2\mu$, contrary to
Claim~\ref{clm:branching}; thus some component of $\mathcal{T}_M-q_i$
contains between $\mu$ and $m-\mu$ terminals, and the edge joining $q_i$
to that component is heavy.

In any tree, every edge on the path between two heavy edges is also
heavy, so the heavy edges form a nonempty connected subtree
$\mathcal{C}_\mu\subseteq\mathcal{T}_M$ containing no vertex of
$V(M)\setminus T$. Every block node $B\in V(\mathcal{C}_\mu)\cap\mathcal{B}_M$
has $d_{\mathcal{T}_M}(B)=2$ by Claim~\ref{clm:block-deg2}, and its two
incident edges induce the same partition of $T$, so both edges are heavy
and $d_{\mathcal{C}_\mu}(B)=2$. Every terminal
$q_i\in V(\mathcal{C}_\mu)\cap T$ with $d_{\mathcal{C}_\mu}(q_i)\ge 2$
has at least two components of $\mathcal{T}_M-q_i$ containing at least
$\mu$ terminals each, so $d_{\mathcal{T}_M}(q_i)=2$ by
Claim~\ref{clm:branching}. Consequently, $\mathcal{C}_\mu$ is an
alternating path
\[
  (q_{i_0},B_1,q_{i_1},B_2,\ldots,B_s,q_{i_s})\qquad(s\ge 1)
\]
in which every internal vertex $B_1,\ldots,B_s$ and
$q_{i_1},\ldots,q_{i_{s-1}}$ has degree $2$ in the entire tree
$\mathcal{T}_M$.

At $q_{i_0}$, the component of $\mathcal{T}_M-q_{i_0}$ containing $B_1$
has at least $\mu$ terminals; for every other edge $q_{i_0}B'$ of
$\mathcal{T}_M$ incident with $q_{i_0}$, the component of
$\mathcal{T}_M-q_{i_0}B'$ containing $q_{i_0}$ has at least $\mu+1$
terminals and $q_{i_0}B'$ is non-heavy, so the component containing $B'$
(which is a component of $\mathcal{T}_M-q_{i_0}$) contains at most
$\mu-1$ terminals. If $d_{\mathcal{T}_M}(q_{i_0})\ge 3$,
Claim~\ref{clm:branching} bounds the total number of terminals in all
components of $\mathcal{T}_M-q_{i_0}$ other than the $B_1$-component by
$(2\mu-1)-\mu=\mu-1$; if $d_{\mathcal{T}_M}(q_{i_0})\le 2$, there is at
most one such component and it again contains at most $\mu-1$ terminals.
The same bound holds at $q_{i_s}$. Including $q_{i_0}$ and $q_{i_s}$
themselves, each end region contains at most $\mu$ terminals, so
$m\le 2\mu+(s-1)$, giving $s-1\ge m-2\mu\ge 3\mu$.

For $1\le r\le s-1$, put $\omega(r)=|N_C[V(Q_{i_r})]|$. We claim that
\begin{equation}\label{eq:neighbourhood-sum}
  \sum_{r=1}^{s-1}\omega(r)\le 3|V(C)|.
\end{equation}
Each internal spine terminal $q_{i_b}$ ($1\le b\le s-1$) separates
$\{q_{i_1},\ldots,q_{i_{b-1}}\}$ from
$\{q_{i_{b+1}},\ldots,q_{i_{s-1}}\}$ in $\BC(M)$, and hence also in $M$
by Lemma~\ref{lem:BC-tree}(2). For $v\in V(C)$, if $\pi(v)=q_{i_j}$ for
some $1\le j\le s-1$, then $v\in N_C[V(Q_{i_r})]$ requires
$|r-j|\le 1$, as otherwise an edge of $M$ between $q_{i_j}$ and
$q_{i_r}$ would bypass an intermediate spine terminal; thus $v$ is
counted at most three times. If
$\pi(v)\notin\{q_{i_1},\ldots,q_{i_{s-1}}\}$, then $v$ cannot belong to
$N_C[V(Q_{i_r})]$ for three indices $a<b<c$, as otherwise the walk
$(q_{i_a},\pi(v),q_{i_c})$ in $M-q_{i_b}$ would bypass $q_{i_b}$; thus
$v$ is counted at most twice. Summing over $v\in V(C)$
proves~\eqref{eq:neighbourhood-sum}.

Since $s-1\ge 3\mu$, each residue class $a\in\{1,\ldots,3\mu\}$ modulo
$3\mu$ intersects $\{1,\ldots,s-1\}$. By~\eqref{eq:neighbourhood-sum},
choose $a\in\{1,\ldots,3\mu\}$ such that
\[
  \sum_{\substack{1\le r\le s-1\\ r\equiv a\ (\mathrm{mod}\ 3\mu)}}
  \omega(r)\le\frac{|V(C)|}{\mu}.
\]
Let $R=\{q_{i_r}:1\le r\le s-1,\ r\equiv a\ (\mathrm{mod}\ 3\mu)\}$, and
put $\Delta S=\bigcup_{q_{i_r}\in R}V(Q_{i_r})\ne\varnothing$. Then
$|N_C[\Delta S]|\le\sum_{q_{i_r}\in R}\omega(r)\le |V(C)|/\mu$, and each
component of $C[\Delta S]$ contains at least one path $Q_{i_r}$ and
therefore intersects $A_y$. Because every internal vertex of the spine
path $\mathcal{C}_\mu$ has degree $2$ in $\mathcal{T}_M$, deleting $R$
splits $\mathcal{T}_M$ into $|R|-1$ internal subpaths (each containing
$3\mu-1$ terminals) and two end subtrees (each containing at most
$3\mu-1$ unselected internal spine terminals together with at most $\mu$
terminals in its end region, hence at most $4\mu-1$ terminals in all).
By Lemma~\ref{lem:terminal-lifting}(1) and~(2), every component $D$ of
$C-\Delta S$ contains at most $4\mu-1$ paths of $\mathcal{Q}$ and
satisfies $\kappa_G(x,D,y)\le 4\mu-1$. Thus~(B) holds.
\end{proof}

The hypothesis $xy\in E(G)$ in Theorem~\ref{thm:blockcut} (and
Claim~\ref{clm:block-deg2}) cannot be dropped: in $K_5-xy$, obtained by
joining every vertex of a triangle $\{q_1,q_2,q_3\}$ to two nonadjacent
vertices $x$ and $y$, there is no $K_5$ minor, yet $M=K_3$ consists of a
single block $B$ of degree $3$ in $\mathcal{T}_M$.

\section{Connectivity reduction}\label{sec:reduction}

In this section we combine Theorem~\ref{thm:blockcut} with a contraction
lemma to construct a small set $S^*$ around any edge $xy\in E(G)$ that
reduces all residual local connectivities to at most
$5\lceil\sqrt{n_0}\rceil-1$ while preserving reachability to $y$ outside
each component.

\begin{lemma}\label{lem:contraction-minor}
Let $G$ be a graph with $xy\in E(G)$, let
$S\subseteq V(G)\setminus\{x,y\}$, and let $C$ be a component of
$G-x-y-S$. Suppose that for every $s\in S\cap N_G(V(C))$, there exists
an $(s,y)$-path in $G-x-V(C)$ \textup{(}we say that $S$ satisfies the
\emph{exterior $y$-reachability condition} for $C$\textup{)}. Let $U_C$
be the component of $G-x-V(C)$ containing $y$, and let $G_C$ be the
graph on $V(C)\cup\{x,z\}$ obtained from $G[V(C)\cup\{x\}\cup V(U_C)]$
by contracting $V(U_C)$ into a new vertex $z$. Then:
\begin{enumerate}
\item[\textup{(1)}] $G_C\preceq G$;
\item[\textup{(2)}] $xz\in E(G_C)$, $G_C-x-z=C$, and if $G$ is connected
then $G_C$ is connected;
\item[\textup{(3)}] $N_{G_C}(x)\cap V(C)=N_G(x)\cap V(C)$ and
$N_{G_C}(z)\cap V(C)=N_G(\{y\}\cup S)\cap V(C)$.
\end{enumerate}
\end{lemma}

\begin{proof}
Since $C\subseteq G-x-y-S$, we have $y\in V(G-x-V(C))$, so $U_C$ is a
well-defined connected subgraph of $G$ disjoint from $\{x\}\cup V(C)$.
Contracting $V(U_C)$ into $z$ gives $G_C\preceq G$ and
$G_C-x-z=G[V(C)]=C$, while $y\in V(U_C)$ and $xy\in E(G)$ yield
$xz\in E(G_C)$.

In~(3), the first equality is immediate. For the second, if
$v\in N_G(V(U_C))\cap V(C)$, choose $w\in V(U_C)$ with $vw\in E(G)$; as
$C$ is a component of $(G-x)-(\{y\}\cup S)$ and
$w\in V(G-x)\setminus V(C)$, we must have $w\in\{y\}\cup S$, so
$v\in N_G(\{y\}\cup S)\cap V(C)$. Conversely, exterior $y$-reachability
for $C$ gives $\{y\}\cup(S\cap N_G(V(C)))\subseteq V(U_C)$, so every
$v\in N_G(\{y\}\cup S)\cap V(C)$ has a neighbour in $V(U_C)$. This
proves~(3). Finally, if $G$ is connected, then
$E_G(V(C),\{x,y\}\cup S)=E_G(V(C),V(G)\setminus V(C))\ne\varnothing$, so
$E_{G_C}(V(C),\{x,z\})\ne\varnothing$ by~(3); together with the
connectedness of $C$ and $xz\in E(G_C)$, this implies that $G_C$ is
connected.
\end{proof}

\begin{theorem}\label{thm:two-phase}
Let $n_0\ge 2$ be an integer and put $\mu=\lceil\sqrt{n_0}\rceil\ge 2$.
Let $G$ be a $K_5$-minor-free graph with $|V(G)|\le n_0$ and
$xy\in E(G)$. Then there exists a subset
$S^*\subseteq V(G)\setminus\{x,y\}$ such that:
\begin{enumerate}
\item[\textup{(1)}] $|S^*|\le\mu-2+\lfloor\mu/5\rfloor$;
\item[\textup{(2)}] $S^*$ satisfies the exterior $y$-reachability
condition for every component $C^*$ of $G-x-y-S^*$;
\item[\textup{(3)}] $\kappa_G(x,C^*,\{y\}\cup S^*)\le 5\mu-1$ for every
component $C^*$ of $G-x-y-S^*$.
\end{enumerate}
\end{theorem}

\begin{proof}
If every component $C$ of $G-x-y$ satisfies
$\kappa_G(x,C,y)\le 5\mu-1$, then $S^*=\varnothing$ satisfies~(1)--(3)
since $\mu-2+\lfloor\mu/5\rfloor\ge 0$. Assume henceforth that some
component $C_0$ of $G-x-y$ satisfies $\kappa_G(x,C_0,y)\ge 5\mu$, so
$|V(C_0)|\ge 5\mu>\mu$.

For $S\subseteq V(G)\setminus\{x,y\}$, define
\[
  \Phi(S)=\sum_D\max\bigl\{0,|V(D)|-\mu\bigr\},
\]
summed over all components $D$ of $G-x-y-S$. Let $D_1,\ldots,D_r$
($r\ge 1$, as $C_0$ is among them) be the components of $G-x-y$ of order
greater than $\mu$. Since $n_0\le\mu^2$, we have
\[
  \Phi(\varnothing)=\sum_{j=1}^r\bigl(|V(D_j)|-\mu\bigr)
  \le |V(G)\setminus\{x,y\}|-r\mu
  \le n_0-2-\mu\le\mu^2-\mu-2=(\mu+1)(\mu-2).
\]

Start with $S=\varnothing$, for which exterior $y$-reachability holds
vacuously. As long as there exists a component $C$ of $G-x-y-S$ with
$\kappa_G(x,C,\{y\}\cup S)\ge 5\mu$ whose minor $G_C\preceq G$ from
Lemma~\ref{lem:contraction-minor} satisfies~(A) of
Theorem~\ref{thm:blockcut} (noting that $G_C$ is $K_5$-minor-free with
$xz\in E(G_C)$, $G_C-x-z=C$ connected, and
$\kappa_{G_C}(x,C,z)=\kappa_G(x,C,\{y\}\cup S)\ge 5\mu$), choose a
vertex $u\in V(C)$ given by Theorem~\ref{thm:blockcut}(A) and replace
$S$ by $S\cup\{u\}$. Let us verify that exterior $y$-reachability is
preserved and $\Phi$ decreases by at least $\mu+1$.

For any component $C'\ne C$ of $G-x-y-S$, we have
$u\notin N_G(V(C'))$, so $C'$ remains a component of
$G-x-y-(S\cup\{u\})$ and exterior $y$-reachability for $C'$ is
unchanged. For any component $C_1$ of $C-u$, every
$s\in S\cap N_G(V(C_1))$ belongs to $S\cap N_G(V(C))$ and thus reaches
$y$ in $G-x-V(C)\subseteq G-x-V(C_1)$. Moreover, by
Theorem~\ref{thm:blockcut}(A) and Lemma~\ref{lem:contraction-minor}(3),
some component $C_2\ne C_1$ of $C-u$ contains a vertex
$v\in N_G(\{y\}\cup S)\cap V(C)$. Since $C$ is connected, $u$ has a
neighbour in $V(C_2)$, so there is a $(u,v)$-path in
$C[V(C_2)\cup\{u\}]\subseteq G-x-V(C_1)$, followed by an edge $vw$ to
some $w\in\{y\}\cup(S\cap N_G(V(C)))$, and (if $w\ne y$) a $(w,y)$-path
in $G-x-V(C)\subseteq G-x-V(C_1)$. Their union contains a $(u,y)$-path
in $G-x-V(C_1)$.

Next, let $C_1,\ldots,C_d$ be the components of $C-u$, ordered so that
$|V(C_1)|\ge\cdots\ge|V(C_d)|$, and put
$h=|\{j:|V(C_j)|>\mu\}|$. Since $|V(C)|\ge 5\mu$ and
$|V(C_1)|\le |V(C)|-1-\mu$, we have
$\Phi(S\cup\{u\})-\Phi(S)=-(|V(C)|-\mu)\le -(\mu+1)$ if $h=0$,
$|V(C_1)|-|V(C)|\le -(\mu+1)$ if $h=1$, and
$\sum_{j=1}^h(|V(C_j)|-\mu)-(|V(C)|-\mu)\le -1-(h-1)\mu\le -(\mu+1)$
if $h\ge 2$.

At termination we obtain a set $S_1\subseteq V(G)\setminus\{x,y\}$
satisfying
\begin{equation}\label{eq:phi-end}
  0\le\Phi(S_1)\le\mu^2-\mu-2-(\mu+1)|S_1|=(\mu+1)(\mu-2-|S_1|),
\end{equation}
so in particular $|S_1|\le\mu-2$.

Now let $\mathcal{C}$ be the set of components $C$ of $G-x-y-S_1$ still
satisfying $\kappa_G(x,C,\{y\}\cup S_1)\ge 5\mu$, and put
$t=|\mathcal{C}|$. If $t=0$, then $S^*=S_1$ already
satisfies~(1)--(3). Assume $t\ge 1$. For each $C\in\mathcal{C}$, we have
$|V(C)|\ge 5\mu$ and Theorem~\ref{thm:blockcut}(A) fails on $G_C$, so
Theorem~\ref{thm:blockcut}(B) yields a nonempty subset
$\Delta S_C\subseteq V(C)$ with $|N_C[\Delta S_C]|\le |V(C)|/\mu$ such
that every component of $C[\Delta S_C]$ intersects
$N_G(\{y\}\cup S_1)\cap V(C)$, and every component $D$ of $C-\Delta S_C$
contains at most $4\mu-1$ pairwise vertex-disjoint
$(N_G(x)\cap V(D),N_G(\{y\}\cup S_1)\cap V(D))$-paths. Put
$S^*=S_1\cup\bigcup_{C\in\mathcal{C}}\Delta S_C$.

Since $\sum_{C\in\mathcal{C}}|V(C)|\le n_0-2<\mu^2$, we have
$5\mu t<\mu^2$, so $t\le\lfloor\mu/5\rfloor$, and the integer
$\sum_{C\in\mathcal{C}}|N_C[\Delta S_C]|\le\sum_{C\in\mathcal{C}}|V(C)|/\mu<\mu$
is at most $\mu-1$; in particular,
$|N_C(\Delta S_C)|=|N_C[\Delta S_C]|-|\Delta S_C|\le\mu-2$ for each
$C\in\mathcal{C}$. Moreover, since $|V(C)|>\mu$ for each
$C\in\mathcal{C}$, it follows from~\eqref{eq:phi-end} that
\[
  \sum_{C\in\mathcal{C}}\bigl(|V(C)|-\mu\bigr)
  \le\Phi(S_1)\le\mu^2-\mu-2-(\mu+1)|S_1|.
\]
Adding $t\mu$ and dividing by $\mu$ gives
\[
  \sum_{C\in\mathcal{C}}|\Delta S_C|
  \le\sum_{C\in\mathcal{C}}\frac{|V(C)|}{\mu}
  \le t+\mu-1-|S_1|-\frac{2+|S_1|}{\mu}
  <t+\mu-1-|S_1|.
\]
Since $|S^*|=|S_1|+\sum_{C\in\mathcal{C}}|\Delta S_C|$ is an integer,
$|S^*|\le\mu+t-2\le\mu-2+\lfloor\mu/5\rfloor$, proving~(1).

To verify~(2) and~(3), notice that distinct components of $G-x-y-S_1$
are nonadjacent in $G$. Thus any component $D$ of $G-x-y-S_1$ not in
$\mathcal{C}$ remains a component of $G-x-y-S^*$ with
$N_G(\{y\}\cup S^*)\cap V(D)=N_G(\{y\}\cup S_1)\cap V(D)$, so~(2)
and~(3) hold for $D$. Otherwise $D$ is a component of $C-\Delta S_C$ for
some $C\in\mathcal{C}$. Any $s\in S^*\cap N_G(V(D))$ belongs either to
$S_1\cap N_G(V(C))$ (reaching $y$ in $G-x-V(C)\subseteq G-x-V(D)$) or to
$\Delta S_C$; in the latter case, the component of $C[\Delta S_C]$
containing $s$ meets some $v\in N_G(\{y\}\cup S_1)\cap V(C)$, routing
$s$ through $C[\Delta S_C]\subseteq G-x-V(D)$ to
$\{y\}\cup(S_1\cap N_G(V(C)))$ and thence to $y$ in $G-x-V(D)$. This
proves~(2). Finally,
\[
  N_G(\{y\}\cup S^*)\cap V(D)
  =\bigl(N_G(\{y\}\cup S_1)\cap V(D)\bigr)\cup
   \bigl(N_C(\Delta S_C)\cap V(D)\bigr).
\]
By Menger's theorem, there is a set $Z_1\subseteq V(D)$ of size at most
$4\mu-1$ separating $N_G(x)\cap V(D)$ from
$N_G(\{y\}\cup S_1)\cap V(D)$ in $D$. Adjoining
$N_C(\Delta S_C)\cap V(D)$ (of size at most $\mu-2$) separates
$N_G(x)\cap V(D)$ from $N_G(\{y\}\cup S^*)\cap V(D)$ in $D$, giving
$\kappa_G(x,D,\{y\}\cup S^*)\le(4\mu-1)+(\mu-2)=5\mu-3\le 5\mu-1$ and
proving~(3).
\end{proof}

\section{Proof of Theorem~\texorpdfstring{\ref{thm:main}}{1.2}}\label{sec:mainproof}

We deduce Theorem~\ref{thm:main} by induction on the order of the graph
from the following rooted partition theorem.

\begin{theorem}\label{thm:inductive-partition}
Let $n_0\ge 2$ be an integer and put $\mu=\lceil\sqrt{n_0}\rceil\ge 2$.
For every connected $K_5$-minor-free graph $G$ with
$2\le |V(G)|\le n_0$ and every edge $xy\in E(G)$, there exists a
partition $\mathcal{P}$ of $V(G)$ of width at most $8\mu$ containing
$\{x\}$ and a part $Z\in\mathcal{P}$ with $y\in Z$ and
$|Z|\le\mu-1+\lfloor\mu/5\rfloor$, such that
$\tw(G/\mathcal{P})\le 2$.
\end{theorem}

\begin{proof}
We proceed by strong induction on $k=|V(G)|\in\{2,\ldots,n_0\}$. For
$k=2$, the partition $\mathcal{P}=\{\{x\},\{y\}\}$ with $Z=\{y\}$ has
$|Z|=1\le\mu-1+\lfloor\mu/5\rfloor$ and $G/\mathcal{P}\cong K_2$ of
treewidth $1$. Assume now that $k\ge 3$ and that the theorem holds for
all orders in $\{2,\ldots,k-1\}$.

Apply Theorem~\ref{thm:two-phase} to $(G,xy)$ to obtain
$S^*\subseteq V(G)\setminus\{x,y\}$ with
$|S^*|\le\mu-2+\lfloor\mu/5\rfloor$, and put $Z=\{y\}\cup S^*$, so
$y\in Z$ and $1\le |Z|\le\mu-1+\lfloor\mu/5\rfloor<8\mu$. Let $H_0$ be
the complete graph $K_2$ on the two parts $\{x\},Z$. If
$V(G)=\{x\}\cup Z$, then $\mathcal{P}=\{\{x\},Z\}$ gives
$G/\mathcal{P}=H_0$ of treewidth $1$. Assume henceforth that
$G-x-y-S^*$ has at least one component.

For each component $C$ of $G-x-y-S^*$, note that $|V(C)|\le k-2$. By
Lemma~\ref{lem:contraction-minor}, contracting the $y$-component $U_C$
of $G-x-V(C)$ into $z_C$ inside $G[V(C)\cup\{x\}\cup V(U_C)]$ yields a
connected $K_5$-minor-free minor $G_C$ of $G$ on $V(C)\cup\{x,z_C\}$
with $xz_C\in E(G_C)$, $G_C-x-z_C=C$,
\[
  A=N_{G_C}(x)\cap V(C)=N_G(x)\cap V(C),\qquad
  B=N_{G_C}(z_C)\cap V(C)=N_G(Z)\cap V(C),
\]
and $\kappa_{G_C}(x,C,z_C)=\kappa_G(x,C,Z)\le 5\mu-1$. We construct a
partition $\mathcal{P}_C$ of $V(C)$ of width at most $8\mu$ and an
auxiliary graph $H_C$ with
$\mathcal{P}_C\subseteq V(H_C)\subseteq\mathcal{P}_C\cup\{\{x\},Z\}$ and
$\tw(H_C)\le 2$ containing every quotient edge within $\mathcal{P}_C$ or
between $\mathcal{P}_C$ and $\{\{x\},Z\}$.

If $B=\varnothing$, then $A\ne\varnothing$ since $G_C$ is
connected. Choose $v\in A$. Applying the induction hypothesis to the
connected $K_5$-minor-free graph $G'=G_C-z_C=G[V(C)\cup\{x\}]$
($2\le |V(G')|=|V(C)|+1\le k-1$) and the edge $xv$ gives a partition
$\mathcal{P}'$ of $V(G')$ of width at most $8\mu$ with
$\{x\}\in\mathcal{P}'$ and $\tw(G'/\mathcal{P}')\le 2$. Put
$\mathcal{P}_C=\mathcal{P}'\setminus\{\{x\}\}$ and
$H_C=G'/\mathcal{P}'$; then $V(H_C)\cap V(H_0)=\{\{x\}\}$.

If $A=\varnothing$, then $B\ne\varnothing$ since $G_C$ is
connected. Choose $v\in B$. Applying the induction hypothesis to the
connected $K_5$-minor-free minor $G'=G_C-x$
($2\le |V(G')|=|V(C)|+1\le k-1$) and the edge $z_Cv$ gives a partition
$\mathcal{P}'$ of $V(G')$ of width at most $8\mu$ with
$\{z_C\}\in\mathcal{P}'$ and $\tw(G'/\mathcal{P}')\le 2$. Put
$\mathcal{P}_C=\mathcal{P}'\setminus\{\{z_C\}\}$, and let $H_C$ be
obtained from $G'/\mathcal{P}'$ by renaming $\{z_C\}$ as $Z$; then
$V(H_C)\cap V(H_0)=\{Z\}$.

Suppose now that $A\ne\varnothing$ and $B\ne\varnothing$. By
Menger's theorem, choose an inclusion-minimal subset
$S_0\subseteq V(C)$ separating $A$ from $B$ in $C$, with
$1\le |S_0|\le 5\mu-1$. Let $D_x$ be the union of the vertex sets of the
components of $C-S_0$ intersecting $A$, and put
$D_y=V(C)\setminus(S_0\cup D_x)$. Since $S_0$ separates $A$ from $B$ in
$C$, we have
\begin{equation}\label{eq:xy-wings}
  E_{G_C}(D_x,D_y)=\varnothing,\qquad
  A\cap D_y=\varnothing,\qquad
  B\cap D_x=\varnothing.
\end{equation}
We verify that $X=\{x\}\cup D_x\cup S_0$ and
$Y=\{z_C\}\cup D_y\cup S_0$ induce connected subgraphs of $G_C$. By the
inclusion-minimality of $S_0$, for each $s\in S_0$ the graph
$C-(S_0\setminus\{s\})$ contains an $(A,B)$-path $P_s$, which passes
through $s$ and avoids $S_0\setminus\{s\}$ (taking $P_s=(s)$ if
$s\in A\cap B$). Its prefix ending at $s$ lies in $D_x\cup\{s\}$ and
meets $A$, while its suffix starting at $s$ lies in $D_y\cup\{s\}$ and
meets $B$; thus every $s\in S_0$ is joined by a path to $x$ in $G_C[X]$
and to $z_C$ in $G_C[Y]$. Every component of $G_C[D_x]$ intersects $A$
by definition, and every component of $G_C[D_y]$ either intersects $B$
or, by the connectedness of $C$ and $E_{G_C}(D_x,D_y)=\varnothing$, has
a neighbour in $S_0$. Hence both $G_C[X]$ and $G_C[Y]$ are connected.

Let $G_x$ be obtained from $G_C[D_x\cup\{x\}\cup Y]$ by contracting $Y$
into $y^*$, and let $G_y$ be obtained from $G_C[D_y\cup\{z_C\}\cup X]$
by contracting $X$ into $x^*$. Then $G_x$ and $G_y$ are connected
$K_5$-minor-free minors of $G_C\preceq G$ with $xy^*\in E(G_x)$,
$z_Cx^*\in E(G_y)$ and
\[
  2\le |V(G_x)|=|D_x|+2\le |V(C)|-|S_0|+2\le k-1,\quad
  2\le |V(G_y)|=|D_y|+2\le k-1.
\]
Applying the induction hypothesis to $(G_x,xy^*)$ and $(G_y,z_Cx^*)$
yields partitions $\mathcal{P}_x$ and $\mathcal{P}_y$ of width at most
$8\mu$ with $\{x\},Z_x\in\mathcal{P}_x$ and
$\{z_C\},Z_y\in\mathcal{P}_y$, where $Z_x=\{y^*\}\cup S_x$
($S_x\subseteq D_x$) and $Z_y=\{x^*\}\cup S_y$ ($S_y\subseteq D_y$)
satisfy $|S_x|,|S_y|\le\mu-2+\lfloor\mu/5\rfloor$. Put
$Z_C=S_0\cup S_x\cup S_y$; then
\[
  1\le |Z_C|\le(5\mu-1)+2\bigl(\mu-2+\lfloor\mu/5\rfloor\bigr)
  \le\frac{37}{5}\mu-5<8\mu.
\]
Set
$\mathcal{P}_C=\{Z_C\}\cup(\mathcal{P}_x\setminus\{\{x\},Z_x\})
 \cup(\mathcal{P}_y\setminus\{\{z_C\},Z_y\})$,
which partitions $V(C)$ into parts of size at most $8\mu$. Let $H_x$ be
obtained from $G_x/\mathcal{P}_x$ by renaming $Z_x$ as $Z_C$, let $H_y$
be obtained from $G_y/\mathcal{P}_y$ by renaming $\{z_C\}$ as $Z$ and
$Z_y$ as $Z_C$, and put $H_C=K_C\cup H_x\cup H_y$, where $K_C$ is the
complete graph $K_3$ on $\{\{x\},Z,Z_C\}$. Because $xy^*\in E(G_x)$ and
$z_Cx^*\in E(G_y)$, the set $V(H_x)\cap V(K_C)=\{\{x\},Z_C\}$ is a
clique of size $2$ in both $H_x$ and $K_C$, and
$V(H_y)\cap V(K_C\cup H_x)=\{Z,Z_C\}$ is a clique of size $2$ in both
$H_y$ and $K_C\cup H_x$. By Lemma~\ref{lem:clique-gluing},
$\tw(H_C)\le 2$, and $V(H_C)\cap V(H_0)=\{\{x\},Z\}$.

By Lemma~\ref{lem:contraction-minor}(3), the edges of $G$ within $V(C)$
or between $V(C)$ and $\{x\}$ or $Z$ coincide with those of $G_C$ within
$V(C)$ or between $V(C)$ and $\{x\}$ or $\{z_C\}$. Every such edge
incident with $D_x\setminus S_x$ is represented in $H_x$ (since
$E_{G_C}(D_x\setminus S_x,S_y\cup\{z_C\})=\varnothing$
by~\eqref{eq:xy-wings}, edges to $S_0$ pass to $y^*\in Z_x$, and edges
to $S_x$ pass to $Z_x$), and likewise every such edge incident with
$D_y\setminus S_y$ is represented in $H_y$. By~\eqref{eq:xy-wings},
$E_{G_C}(D_x\setminus S_x,D_y\setminus S_y)=\varnothing$, while all
possible edges among $\{x\},Z,Z_C$ belong to $K_C$.

Finally, put $\mathcal{P}=\{\{x\},Z\}\cup\bigcup_C\mathcal{P}_C$ over
all components $C$ of $G-x-y-S^*$. Each $H_C$ intersects $H_0$ and the
union of the preceding auxiliary graphs in a nonempty subset of
$\{\{x\},Z\}$, which is a clique of size $1$ or $2$ in both. By
Lemma~\ref{lem:clique-gluing}, $\widehat{H}=H_0\cup\bigcup_C H_C$
satisfies $\tw(\widehat{H})\le 2$. Since distinct components of
$G-x-y-S^*$ are nonadjacent in $G$ and $\{x\}Z\in E(H_0)$, we have
$G/\mathcal{P}\subseteq\widehat{H}$, and hence
$\tw(G/\mathcal{P})\le\tw(\widehat{H})\le 2$.
\end{proof}

\begin{proof}[Proof of Theorem~\ref{thm:main}]
Let $G$ be an $n$-vertex $K_5$-minor-free graph ($n\ge 1$). If $n=1$,
then $G\cong K_1$ is isomorphic to a subgraph of $K_1\boxtimes K_8$ with
$\tw(K_1)=0\le 2$. Assume $n\ge 2$, put $n_0=n$ and
$\mu=\lceil\sqrt{n}\rceil\ge 2$, and let $G_1,\ldots,G_d$ be the
components of $G$. For each $1\le c\le d$, if $|V(G_c)|=1$ put
$\mathcal{P}_c=\{V(G_c)\}$ (so $\tw(G_c/\mathcal{P}_c)=0$), and if
$|V(G_c)|\ge 2$ choose an edge $x_cy_c\in E(G_c)$ and apply
Theorem~\ref{thm:inductive-partition} to $(G_c,x_cy_c)$ to obtain a
partition $\mathcal{P}_c$ of $V(G_c)$ of width at most $8\mu$ with
$\tw(G_c/\mathcal{P}_c)\le 2$. Put
$\mathcal{P}=\bigcup_{c=1}^d\mathcal{P}_c$. Then
$G/\mathcal{P}=\bigcup_{c=1}^d(G_c/\mathcal{P}_c)$ is a vertex-disjoint
union of nonempty graphs of treewidth at most $2$, so
$\tw(G/\mathcal{P})\le 2$ by Lemma~\ref{lem:clique-gluing}. By
Observation~\ref{obs:quotient}, $G$ is isomorphic to a subgraph of
$(G/\mathcal{P})\boxtimes K_{8\lceil\sqrt{n}\rceil}$.
\end{proof}

\section{Open problems}\label{sec:concluding}

We close with two open questions suggested by Theorem~\ref{thm:main} and
recent blow-up results. Recall that a graph is \emph{outerplanar} if it
is $\{K_4,K_{2,3}\}$-minor-free (a subclass of the graphs of treewidth
at most $2$ that includes all fans). Since Distel et al.~\cite{DDJMMW26} embedded proper minor-closed classes into
$O_t(\sqrt{n}\log^2 n)$-blow-ups of fans, it is natural to ask whether
the logarithmic factor can be removed for $K_5$-minor-free graphs.

\begin{question}\label{ques:outerplanar-fan}
Is every $n$-vertex $K_5$-minor-free graph \textup{(}$n\ge 1$\textup{)}
isomorphic to a subgraph of $H\boxtimes K_{O(\sqrt{n})}$ for some
outerplanar graph $H$, or even for some fan $H$?
\end{question}

Combining Theorem~\ref{thm:main} ($t=5$, $\tw(H)\le 2$) with Distel's
theorem~\cite{Dis25} ($\tw(H)\le 3$ for general $K_t$-minor-free graphs)
also raises the question of whether treewidth $2$ suffices for all
$K_t$-minor-free graphs.

\begin{question}\label{ques:Kt-tw2}
For every integer $t\ge 6$, is every $n$-vertex $K_t$-minor-free graph
\textup{(}$n\ge 1$\textup{)} isomorphic to a subgraph of
$H\boxtimes K_{O_t(\sqrt{n})}$ for some graph $H$ of treewidth at most
$2$?
\end{question}

\section*{Acknowledgements}
This work was partially supported by the Foundation for Cultivated Young Talents of Fujian Province, China (Grant No. 2026350294), by the Natural Science Foundation of Fujian Province, China (Grant No. 2026J001968), by the Youth Foundation of Fujian Province (Grant No. JZ240035), by the Minnan Normal University Foundation (Grant No. KJ2023002), and by the Fujian Key Laboratory of Granular Computing and Applications (Minnan Normal University), the Institute of Meteorological Big Data-Digital Fujian, and the Fujian Key Laboratory of Data Science and Statistics.


\end{document}